\documentclass[reqno,english,12pt,a4paper]{amsart}
\usepackage{geometry}
\usepackage{amsfonts,amsmath,amssymb,amsthm}
\usepackage{color}
\usepackage{graphicx}

\usepackage[colorlinks=true]{hyperref}

\theoremstyle{definition}
\newtheorem{theorem}{Theorem}[section]
\newtheorem{lemma}[theorem]{Lemma}
\newtheorem{remark}[theorem]{Remark}
\newtheorem{proposition}[theorem]{Proposition}
\newtheorem{corollary}[theorem]{Corollary}

\numberwithin{equation}{section}

\newcommand{\R}{\mathbb{R}}

\newcommand{\inn}{\mathrm{in}\,}
\newcommand{\on}{\mathrm{on}\,}

\title{On nonnegative solutions of semilinear elliptic equations in half spaces}

\author[Z. Qian]{Zhenye Qian}
\address{Department of Mathematics, The Chinese University of Hong Kong, Shatin, New Territories,
	Hong Kong.}
\email{zyqian@math.cuhk.edu.hk}

\author[S. Wang]{Song Wang}
\address{Department of Mathematics, The Chinese University of Hong Kong, Shatin, New Territories,
	Hong Kong.}
\email{songw@math.cuhk.edu.hk}

\author[J. Wei]{Juncheng Wei}
\address{Department of Mathematics, The Chinese University of Hong Kong, Shatin, New Territories,
	Hong Kong.}
\email{wei@math.cuhk.edu.hk}

\begin{document}

\begin{abstract}
In this paper, we consider the \textit{nonnegative} solutions to $-\Delta u=f(u)$ on the half space $\R^N_+$ for all $N\ge 2$ with Dirichlet boundary condition, where $f$ is Lipschitz continuous. When $f(0)<0$, we prove that every such solution is either strictly increasing or one-dimensional and periodic solution. The proof is based on comparing the growth of the reflection error in moving plane with the defect to the limiting periodic profile. Moreover, for general $f$, we also proved that every \textit{bounded positive} solution is one-dimensional. The key is a strong comparison principle established by a new height-dependent \textit{sliding} method. In a word, we resolved the the monotonicity problems and the symmetry conjecture of Berestycki, Caffarelli and Nirenberg \cite{BCN97}.
\end{abstract}

\maketitle
\raggedbottom

\section{Introduction}\label{sec:intro}
\subsection{History and main results}

Let $N\geq2$ and write $(x,y)\in\R^{N-1}\times\R$. For
$0<H\leq\infty$, we set the slab
\[
 \Sigma_H=\{(x,y)\in\R^N:0<y<H\},\qquad \Sigma_\infty=\R^N_+;
\]
and consider the following Dirichlet problem
\begin{equation}\label{eq:problem}
 \begin{cases}
 -\Delta u=f(u)&\inn\Sigma_H,\\
 u\geq0&\inn\Sigma_H,\\
 u=0&\on\{y=0\},
 \end{cases}
\end{equation}
where $f:[0,\infty)\to\R$ is
Lipschitz continuous with constant $K$ and $u\in C^2(\Sigma_H)\cap C^0(\Sigma_H\cup\{y=0\})$.

The study of problem \eqref{eq:problem} in a half space is closely related
to Liouville-type theorems for semilinear elliptic equations. Indeed, in deriving a priori estimates for positive solutions in
smooth bounded domains, a blow-up argument near the boundary leads naturally to a problem in a half space. A classical example is the so-called Lane-Emden equation $-\Delta u=u^p$. In 1981, Gidas and Spruck \cite{GS81} proved that, for $N\geq3$ and $1<p\leq(N+2)/(N-2)$, this equation admits \textit{no} \textit{positive} solution in $\R^N_+$. More generally, \eqref{eq:problem} arises as a limiting problem for the singularly
perturbed equation $-\varepsilon^2\Delta u=f(u)$ near the boundary, see also \cite{DS06,Dancer09,Dancer10,Sourdis12,BG26,BGW26,BF26}. Here, even if the original solutions are positive, the limiting solution may vanish at some interior
point when $f(0)<0$. On the other hand, for general nonlinearities $f$, two fundamental questions concerning \eqref{eq:problem} are the \textit{monotonicity} of $u$ in the
direction orthogonal to the boundary and its \textit{one dimensional symmetry}. A basic tool in the study of both questions is the
method of moving planes, which goes back to Alexandrov \cite{Alexandrov62} and Serrin \cite{Serrin71}. We refer to the
classical works of Gidas, Ni and Nirenberg \cite{GNN79,GNN81} and to Berestycki and Nirenberg \cite{BN91} for further developments of the moving plane and sliding methods.\\

To present our results, we recall some seminal works more precisely concerning the first question. For \textit{bounded} positive solutions in a half space, Dancer \cite[Theorem~2]{Dancer92} proved that $\partial_yu>0$ provided
that either $f(0)>0$ or $f(0)=0$ and $f'(0)\geq0$. Later, Berestycki, Caffarelli and Nirenberg \cite{BCN96,BCN97}
established the monotonicity of positive solutions in $\Sigma_{H/2}$ for $f(0)\geq0$, without any boundedness assumption on $u$. In dimension two, they further removed the sign condition on $f(0)$ in two dimension by a rotation line argument, see \cite[Theorems~1.1 and~1.1$'$]{BCN97}. On the other hand, when $f$ is merely locally Lipschitz continuous and $f(0)\geq0$, Farina \cite[Theorem~3.1]{Farina20} proved the
monotonicity in $\R^N_+$ under the assumption that $u$ is bounded on every strip of finite height. More recently, Sciunzi and Vuono
\cite[Theorem~1.4]{SV25} developed a rotating plane method in higher dimensions and obtained the same conclusion under a directional
boundedness assumption on finite strips, provided that $\lim_{t\to0^+}f(t)/t$ exists and belongs to $[0,\infty)$. Now, we are concerned here with the case $f(0)<0$. In 1997, Berestycki, Caffarelli and Nirenberg raised the following question
for slabs and half spaces, see \cite[pp.~71-72]{BCN97}.

\medskip
\noindent\textbf{Conjecture 1} (Berestycki-Caffarelli-Nirenberg).
\textit{Let $N\geq3$ and $f(0)<0$. Is every positive solution of
\eqref{eq:problem} strictly increasing in the $y$-direction in
$\Sigma_{H/2}$?}
\medskip

For more recently, Beuvin, Farina and Sciunzi \cite{BFS26} established several monotonicity results in general continuous epigraphs, including the half space. Berestychi, Graham and Wei\cite[Proposition 2.3]{BDW} also proved the strict monotonicity of bounded positive solutions in uniformly Lipschitz epigraphs bounded from below for two classes of nonlinearities satisfying $f(0)=0$ and $f'(0)<0$. When $f(0)<0$, the moving plane method can be started under suitable growth assumptions on $u$, see \cite[Corollary~5.5]{BFS26}. However, the main difficulty lies in continuing the moving plane method results. In fact, if the moving plane stops at a \textit{finite} height and contact occurs only at infinity, the positivity of $u$ alone gives \textit{no} contradiction. Instead, our first result answers the above question in the affirmative, which, to the best of our knowledge, is the first essential result in higher dimensions.

\begin{theorem}\label{thm:monotonicity}
Let $u$ be a \textit{positive} solution of \eqref{eq:problem} with $f(0)<0$. Then
\begin{equation}\label{eq:monotonicity}
 \partial_y u>0\quad\inn\Sigma_{H/2},\quad \mbox{and}\quad
 u(x,y)<u(x,2\lambda-y)\quad\inn\Sigma_\lambda,\ 0<\lambda<H/2.
\end{equation}
In particular, $\partial_y u>0$ in $\R^N_+$ if $H=\infty$.
If $H<\infty$ and $u$ extends continuously by zero to $\{y=H\}$, then
$u(x,y)=u(x,H-y)$ in $\Sigma_H$.
\end{theorem}

To see the role of positivity in Theorem~\ref{thm:monotonicity},
let us recall the model problem $f(u)=u-1$ considered in \cite[p.~73]{BCN97}. In this case, $u(x,y)=1-\cos y$ is a nonnegative solution which vanishes on each hyperplane
$\{y=2k\pi\}$, $k=1,2,\ldots$. In \cite[Proposition~1.6]{BCN97}, they proved the nonexistence of bounded positive solutions in dimensions two and three and conjectured the same conclusion in arbitrary dimensions. In fact, one may ask whether $1-\cos y$ is the \textit{only}
nonnegative solution. Farina and Soave \cite[Theorem~1.1]{FSo13} gave an affirmative answer for $N=2,3$ provided that $u$ is
bounded on every strip of finite height. This assumption was removed by Farina and Sciunzi \cite[Theorem~1.2]{FS16} for $N=2$
and by Cort\'azar, Elgueta and Garc\'ia-Meli\'an \cite[Corollary~2]{CEGM16} in arbitrary dimensions.

More generally, for $f(0)<0$, let $u_0$ denote the solution of
\begin{equation}\label{eq:ode}
 -u_0''=f(u_0),\qquad u_0(0)=u_0'(0)=0,
\end{equation}
on its maximal interval of nonnegativity. We refer to Dancer \cite{Dancer09} for an earlier study of the moving plane method in this case. In two dimension, \cite[Theorems~1.1 and~1.5]{FS16} showed that every nonnegative solution is either positive and strictly increasing in $y$, or
one dimensional and \textit{periodic}, in which case it coincides with
$u_0$. See also \cite{FS17} for a further extension.

In arbitrary dimensions, an important observation due to \cite[Lemma~6]{CEGM16} is that, if the first alternative fails, then there exists a sequence
$\{x_j\}_{j\ge 1}$ in $\R^{N-1}$ such that $u(x_j+x,y)\to u_0(y)$ locally in $\overline{\R^N_+}$. Then, under the additional assumptions that $u\geq u_0$, they proved that $u=u_0$; also seeing Subsection~\ref{subsec: proof}. However, in the following theorem, we remove the assumptions.

\begin{theorem}\label{thm:classification}
Let $H=\infty$ and let $u$ be a \textit{nonnegative} solution
of \eqref{eq:problem} with $f(0)<0$. Then exactly one of the
following holds.
\begin{enumerate}
 \item[(i)] $u>0$ and $\partial_y u>0$ in $\R^N_+$.
 \item[(ii)] $u_0$ is nonnegative and periodic, and $u(x,y)=u_0(y)$ in $\R^N_+$.
\end{enumerate}
\end{theorem}

Next, we turn to the \textit{one dimensional symmetry} of \textit{bounded} positive solutions in half space. In what follows, we set $H=\infty$ and $M=\sup_{\R^N_+}u$ whenever $u$ is bounded. In 1993, the authors in \cite{BCN93} proved
the following criterion for bounded positive solutions of \eqref{eq:problem} (see also \cite[Theorem~1.4]{BCN97})
\begin{equation}\label{eq:criterion}
 f(M)\leq0\quad\Longrightarrow\quad u(x,y)=g(y).
\end{equation}
Moreover, in this case, $f(M)=0$. On the other hand, the
equation readily gives the opposite inequality $f(M)\geq0$.
Indeed, at a maximum point of
$u(x,y)-\varepsilon\sqrt{1+|x|^2+y^2}$ we have
$f(u)\geq-N\varepsilon$ for all sufficiently small $\varepsilon>0$. Letting $\varepsilon\to0$ yields the assertion. The question is whether $f(M)$ can be strictly positive. Thus, in \cite[p.~73]{BCN97}, they made the following conjecture.

\medskip
\noindent\textbf{Conjecture 2} (Berestycki-Caffarelli-Nirenberg).
\textit{Let $u$ be a bounded positive solution of \eqref{eq:problem}
in $\R^N_+$. Then $f(M)=0$ and consequently $u$ is one dimensional.}
\medskip

Later, by a geometric approach, Farina and Valdinoci \cite[Theorems~1.3 and~1.5]{FV10} obtained one dimensional symmetry in dimension two under the weaker assumption that $\nabla u$ is bounded. In dimension three, they removed the $C^1$ assumption on $f$, retaining the condition $f(0)\geq0$. In higher dimensions, several results have been obtained under additional assumptions on the nonlinearity. For instance, for the
Lane-Emden equation, Chen, Lin and Zou \cite{CLZ14} proved the
nonexistence of bounded positive solutions for every $p>1$ in arbitrary dimensions. For $f\ge 0$, Dupaigne
and Farina \cite{DF22} established one dimensional symmetry up to dimension $N=11$. Their result also applies to a class of sign-changing nonlinearities. In connection with Dancer's conjecture on \textit{stable} solutions in the whole space, Liu, Wang, Wei and Wu \cite{LWWW24} obtained one dimensional symmetry for bounded positive stable solutions in a half space in arbitrary dimensions, under
the assumption that $f(0)\geq0$ and additional structural conditions on $f$. 

Additionally, in more general setting of uniformly Lipschitz epigraphs bounded from below, the authors of \cite[Theorem 1.1 and 1.3]{BGW26} established uniqueness of bounded positive solutions for unbalanced bistable nonlinearities and nonexistence for field-type nonlinearities. Hence, in the half space, uniqueness immediately implies that one dimensional symmetry by horizontal translation invariance. In the end, for more related monotonicity and Liouville-type results, we refer the readers to see also \cite{DSS22,DFP23,SV25,BFS26,LS26}.

Combining Theorem~\ref{thm:monotonicity} with
\cite[Corollary~1.3]{BCN97}, we now have $\partial_yu>0$ in $\R^N_+$ for every positive solution of \eqref{eq:problem}, regardless of the sign of $f(0)$. In the following theorem, we show that boundedness further implies one dimensional symmetry, thus proving the above conjecture in arbitrary dimensions.

\begin{theorem}\label{thm:symmetry}
Let $H=\infty$ and let $u$ be a \textit{bounded positive} solution of \eqref{eq:problem}. Then
\begin{equation}\label{eq:symmetry}
 f(M)=0,\qquad u(x,y)=g(y)\quad\inn\R^N_+,
\end{equation}
where $g\in C^2([0,\infty))$, $g(0)=0$ and $g'(y)>0$ for every $y>0$.
\end{theorem}

\begin{remark}
The \textit{boundedness} assumption in Theorem~\ref{thm:symmetry}
is necessary. Indeed, as observed in \cite[p.~72]{BCN97}, the
function $u(x,y)=ye^{x_1}$ is an unbounded positive solution of
\eqref{eq:problem} in $\R^N_+$ with $f(s)=-s$, and it depends on
both $x_1$ and $y$.
\end{remark}

Indeed, as a consequence, our results leads to the whole classification of the nonnegative bounded solutions to \eqref{eq:problem} in half space:
\begin{corollary}
Let $H=\infty$ and $f:[0,\infty)\to\mathbb R$ be Lipschitz continuous. Then every \textit{bounded} nonnegative solution to \eqref{eq:problem} is one dimensional. More precisely, exactly one of the following holds:\begin{enumerate}
    \item [(i)] $u\equiv 0$;
    \item [(ii)] $u(x,y)=g(y),\ g'>0$;
    \item [(iii)] $u(x,y)=u_0(y)$, $u_0$ is periodic.
\end{enumerate}
Moreover, the case (i) holds only if $f(0)=0$, while the case (iii) holds only if $f(0)<0$.
\end{corollary}

\begin{remark}
Both the periodic profile $u_0$ in
Theorem~\ref{thm:classification}~(ii) and the monotone profile $g$ in Theorem~\ref{thm:symmetry} solve the same \textit{autonomous} equation
\begin{equation}\label{eq:ode-profile}
 -u''=f(u),\qquad u(0)=0,\qquad u'(0)=\beta\geq0.
\end{equation}
Indeed, setting $F(s)=\int_0^s f(t)\,dt$, we have $\frac12(u')^2+F(u)=\frac12\beta^2$. For the periodic profile, evaluating this identity at a maximum gives $F(\max u_0)=0$, since $u_0'(0)=0$. On the other hand, since $g(y)\to M$, there exist $y_j\to\infty$
such that $g'(y_j)\to0$ by the mean value theorem. Hence
\[
 g'(0)=\sqrt{2F(M)},\qquad
 \lim_{y\to\infty}g(y)=M,\qquad f(M)=0.
\]
In particular, if $F(M)=0$, then $g'(0)=0$. By positivity and uniqueness for the Cauchy problem, we necessarily have $f(0)<0$ and $g=u_0$. In this case $u_0$ itself is strictly increasing.
\end{remark}

In order to prove Theorem~\ref{thm:symmetry}, it suffices, in view of \eqref{eq:criterion}, to show that $f(M)=0$. Following
\cite[Section~3]{Dancer92} and 
\cite[Section~3]{BCN97}, we consider the limit
$v(x):=\lim_{y\to+\infty}u(x,y)$, which exists by the monotonicity and boundedness of $u$. Then
\begin{equation}\label{eq: vvv}
 -\Delta_x v=f(v)\quad\inn\R^{N-1},\qquad
 u(x,y)\leq v(x)\leq M.
\end{equation}

Let us briefly recall how the restriction on the dimension enters the proof of \cite[Proposition~3.1]{BCN97}. For $f\in C^1$, each directional derivative of $v$ solves the linearized equation $-\Delta_x v_e=f'(v)v_e$ in $\R^{N-1}$. To show that $v_e$ does \textit{not} change sign, the authors applied a result on Schr\"odinger operators, namely \cite[Theorem~1.7]{BCN97}, for which the
boundedness of $v_e$ suffices when $N-1\leq2$. On the other hand, another natural approach is to use the stability of $v$. Indeed, the positivity of $\partial_yu$ implies the stability of $u$, which in turn yields the stability of $v$ by passing to the limit. Thus one may apply Liouville-type theorems for stable solutions in the whole space, as in
\cite{DF22,LWWW24}. However, already for $N-1\geq11$, the equation $-\Delta_xv=v^p$ in $\R^{N-1}$ admits \textit{nonconstant} bounded
positive stable solutions for $p$ sufficiently large, see \cite{DF22}.

However, here, the key observation is that, in addition to the equation satisfied by $v$, we have the pointwise comparison $u(x,y)\leq v(x)$
in \eqref{eq: vvv}. We shall show that one may in fact compare $u(x,y)$ with $v(z)$ for \textit{any} $x,z\in\R^{N-1}$. Taking the supremum in $(x,y)$ gives $M\leq\inf_{\R^{N-1}}v$, whence $v\equiv M$. For more details, we refer the readers to Subsection~\ref{subsec: proof}. More generally, we establish the following comparison principle.

\begin{theorem}\label{thm:comparison}
Let $u\in C^2(\R^N_+)\cap C^0(\overline{\R^N_+})$
and $v\in C^2(\R^{N-1})$ be nonnegative functions
satisfying
\begin{equation}\label{eq:comparison-hypotheses}
 \begin{cases}
 -\Delta_x v=f(v)&\inn\R^{N-1},\\
 -\Delta u\leq f(u)&\inn\R^N_+,\\
 u=0&\on\{y=0\}.
 \end{cases}
\end{equation}
If $u(x,y)\leq v(x)$ for every $(x,y)\in\R^N_+$,
then
\begin{equation}\label{eq:comparison}
 \sup_{(x,y)\in\R^N_+}u(x,y)
 \leq\inf_{x\in\R^{N-1}}v(x).
\end{equation}
\end{theorem}

\begin{remark}\label{rmk: uv}
We emphasize that $v$ need \textit{not} be the limit of $u$.
Moreover, neither $u$ nor $v$ is assumed to be bounded, and no
monotonicity of $u$ is required.
\end{remark}

\begin{proof}[Proof of Theorem~\ref{thm:symmetry}]
By Theorem~\ref{thm:monotonicity} if $f(0)<0$, and by
\cite[Corollary~1.3]{BCN97} if $f(0)\geq0$, we have
$\partial_yu>0$. Hence $u(x,y+j)\to v(x)$ pointwise and, up to
a subsequence, in $C^2_{\mathrm{loc}}(\R^N)$ by interior elliptic
estimates. Thus \eqref{eq: vvv} holds and, by
Theorem~\ref{thm:comparison}, we obtain
\[
 M\leq\inf_{\R^{N-1}}v\leq\sup_{\R^{N-1}}v\leq M.
\]
Consequently, $v\equiv M$ and $f(M)=0$. By \eqref{eq:criterion},
we have $u(x,y)=g(y)$. Finally, since $g(0)=0$ and $g''=-f(g)$
has a finite limit as $y\to0^+$, we obtain $g\in C^2([0,\infty))$.
\end{proof}

\subsection{Outline of the proof}\label{subsec: proof}
Now, we present the main ideas of the proof.

For Theorems\ref{thm:monotonicity} and \ref{thm:classification}, following Farina and Sciunzi \cite{FS16}, the issue lies on $\bar{\lambda}<H/2$, where $\bar{\lambda}$ is the threshold of moving plane, where the infinite horizontal translations of $u$ lead to a periodic profile $u_0$ in the hull of $u$ introduced by Dancer \cite[Section~3]{Dancer92} that is a periodic solution vanishing on $\{y=2k\bar{\lambda}\}_{k\ge 0}$. Indeed, we shall show that, it is \textit{impossible} for $u>0$ that the limit profile loses the positivity. Hence, however, more than the apriori assumption $u\ge u_0$ in \cite{CEGM16}, we introduce the \textit{profile defect} quantitatively, say $E$ in \eqref{eq:errors}:
\[E(x)=\max_{0\leq y\leq3\bar{\lambda}/2}|u(x,y)-u_0(y)|,\]
which measure the distance to $u_0$. Moreover, the reflection error $D$ for moving plane is comparable with $E$ in different sizes, seeing Propositions~\ref{prop:D} and \ref{prop:E}. However, by Propositions~\ref{prop:D} and~\ref{prop:E}, $D$ grows at most subexponentially near zero, while
$E$ more than doubles within a fixed distance whenever it is sufficiently small. Therefore, these two different growth behaviors finally lead to a contradiction.\\

For Theorem~\ref{thm:comparison}, we introduce a new height-dependent sliding method, which makes us to compare the values of $u$ and its limit $v$ in different points $x\in \R^{N-1}$. Hence, we put the translation function (seeing \eqref{eq:slide}):
\[s_\lambda(y)=\lambda\left(1-\frac{y}{d}\right)^2\]
into $h_\lambda(x,y)=v(x+s_\lambda(y)e)-u(x,y)$, where $e\in S^{N-2}$. However, this leads to a differential inequality, say
\[(-\Delta+K)h_\lambda \geq-s_\lambda''v_e-(s_\lambda')^2v_{ee}\]
Thus, the key issue is to determine the \textit{sign} of the
right hand side near a possible first contact.
Indeed, making use of the comparisons for all
intermediate horizontal translations, we obtain
\[
 -v_e\geq\frac{m}{4s},\qquad
 |v_{ee}|\leq C_0\frac ms,
\]
where $m=h_0(x,y)$ and $s=s_\lambda(y)$, see
Lemma~\ref{lem:derivative}. Therefore, it suffices
to require $s''>0$ and $(s')^2\ll s''$.
This naturally motivates our choice of the quadratic
displacement, since
\[
 (s_\lambda')^2=2s_\lambda s_\lambda''
 \leq2\lambda s_\lambda'';
\]
see more in \eqref{eq:quadratic}
Therefore, finally, taking $\lambda$ sufficiently small,
independently of $d$, we may exclude the first
contact by the maximum principle.

\begin{remark}
The choice of the quadratic displacement in \eqref{eq:slide} is \textit{not} essential. Indeed, for any $p>1$, setting $s_\lambda(y)=\lambda(1-y/d)^p$, we have
    \[
     (s_\lambda')^2
     =\frac{p}{p-1}s_\lambda s_\lambda'',
    \]
and the same argument applies.
\end{remark}

\subsection{Further comments}
We conclude with a few comments on the possible applications of our two methods to other rigidity and comparison problems in elliptic PDEs and geometry:
    \begin{enumerate}
            \item The idea of \textit{defect comparison} may be useful in other rigidity problems where a comparison argument reaches a critical position. Indeed, the key observation here is that the reflection error and the profile defect have incompatible growth properties, although they need not be quantitatively equivalent. It would be interesting to investigate whether a similar argument applies to other variational problems admitting \textit{canonical} limiting profiles, such as the Talenti bubbles \cite{Talenti76,BE91,CFM18,FG20,DSW25}, minimal cones \cite{HS85,Simon93,Szekelyhidi26} and tangent maps of harmonic maps \cite{SU82,Simon83,GW89,CN13,NV17}. See also the recent work of Ciraolo, Cozzi and Gatti \cite{CCG25} on the quantitative moving plane method for semilinear elliptic equations.
            \item  The \textit{height-dependent sliding method} allows more flexibility in the choice of translations. Here, we emphasize that no additional assumptions of $v$ is assumed, as in Remark~\ref{rmk: uv}. Instead, the required derivative estimates near a possible contact point follow from the comparisons for all intermediate translations, see Lemma~\ref{lem:derivative}. 
\end{enumerate}

\vspace{0.8em}
In fact, both methods are expected to extended to the \textit{epigraph} case. Indeed, Theorem~\ref{thm:comparison} also has an application to semilinear elliptic equations in epigraphs. We refer to the recent works of Berestycki, Graham and Wei \cite{BG26,BGW26}, and Beuvin, Farina and Sciunzi \cite{BFS26} as we mentioned above. More precisely, let $\Omega_\varphi:=\{(x,y)\in\R^{N-1}\times\R: y>\varphi(x)\}$, where $\varphi$ is globally Lipschitz and bounded from below. If $f(0)\geq0$ and $u$ is a bounded positive solution of 
\[
 \begin{cases}
 -\Delta u=f(u)&\inn\Omega_\varphi,\\
 u=0&\on\partial\Omega_\varphi,
 \end{cases}
\]
then, setting $M:=\sup_{\Omega_\varphi}u$, we have
\[
 \partial_yu>0,\qquad f(M)=0,\qquad
 \lim_{y\to+\infty}u(x,y)=M
\]
locally uniformly in $x\in\R^{N-1}$.
This follows by combining the monotonicity result
of \cite[Theorem~1.2]{BFS26} with
Theorem~\ref{thm:comparison}.
Compare also with \cite[Lemma~2.5]{BGW26}
for bistable nonlinearities.

More than $f(0)\ge 0$ in \cite{BFS26}, using the defect comparison at the threshold position of the moving plane, one may expect to obtain the same monotonicity and one dimensional periodic result as Theorems~\ref{thm:monotonicity} and ~\ref{thm:classification} for the suitable epigraph domain.

\subsection{Organization}
The paper is organized as follows. In
Section~\ref{sec:preliminaries}, we recall the moving plane method, the limiting profile $u_0$ and
present the linearization around it. In Section~\ref{sec:growth}, we establish the different growth estimates for $D$ and
the profile defect $E$; and in Section~\ref{sec:sliding}, we develop the height-dependent sliding method and
derive the key derivative estimates near a possible contact point. Finally, in Section~\ref{sec:proofs}, we complete the proofs of Theorems~\ref{thm:monotonicity},
\ref{thm:classification} and~\ref{thm:comparison}.

\section{Preliminaries}\label{sec:preliminaries}

Throughout this section and Section~\ref{sec:growth}, we assume that $f(0)<0$ and $u$ is a \textit{nonnegative} solution to
\eqref{eq:problem}. To begin with, we recall the well-known moving plane method, with the notations in \cite{FS16} and the argument of the \textit{hull} of function in
\cite{CEGM16}; See also in \cite{Dancer92,BCN97,Dancer09}.

\subsection{The moving plane method}\label{subsec:plane}
For $0<\lambda<H/2$, we set
\[u_\lambda=u\circ R_\lambda,\qquad w_\lambda=u_\lambda-u,\]
where
\[R_\lambda(x,y)=(x,2\lambda-y).\]
Thus $w_\lambda$ is antisymmetric with respect to
$T_\lambda=\{y=\lambda\}$. On the other hand, as in \cite{FS16}, we define:
\begin{equation}\label{eq:lambda}
 \Lambda=\{\lambda\in(0,H/2):u\leq u_\mu\ \inn\Sigma_\mu
                 \mbox{ for every }0<\mu\leq\lambda\},
 \qquad \bar{\lambda}=\sup\Lambda.
\end{equation}
Next, we recall the following standard result of the moving
plane method, whose proof is refered to \cite[Lemma~3.1 and
(3.9)-(3.10)]{FS16} for the planar case and to
\cite[proof of Lemma~6]{CEGM16} for arbitrary dimensions.
\begin{lemma}\label{lem:plane}
We have $\Lambda\neq\varnothing$,
$0<\bar{\lambda}\leq H/2$, and
\begin{equation}\label{eq:strict-reflection}
u<u_\lambda\quad\inn\Sigma_\lambda\quad0<\lambda<\bar{\lambda},
 \quad \mbox{and}\quad  \partial_y u>0\quad\inn\Sigma_{\bar{\lambda}}.
\end{equation}
In particular, if $\bar{\lambda}<H/2$, then either $w_{\bar{\lambda}}\equiv0$,  or
$w_{\bar{\lambda}}>0$ in $\Sigma_{\bar{\lambda}}$. In the latter case, we have
$\partial_y u>0$ on $T_{\bar{\lambda}}$.
\end{lemma}

\subsection{The hull of function $u$}\label{subsec:profile}
In view of Lemma~\ref{lem:plane}, to prove Theorems~\ref{thm:monotonicity} and~\ref{thm:classification},
it remains to consider the case where the moving plane
\textit{stops} before $H/2$, namely,
$\bar{\lambda}<H/2$, allowing also $H=\infty$; see in Remark~\ref{rmk: contradiction} below.

Following the idea of Dancer \cite{Dancer09}, we define
the \textit{hull} of $u$ by
\[
 \mathcal{H}(u):=
 \overline{\{u(\cdot+\xi,\cdot):\xi\in\R^{N-1}\}}
 ^{C^1_{\mathrm{loc}}}.
\]
We shall see that $u_0\in\mathcal{H}(u)$. More precisely,
there exists a sequence $\{(x_j\}_{j\ge 1}\subset\R^{N-1}$ with
$|x_j|\to\infty$ such that
\[
 u(x+x_j,y)\longrightarrow u_0(y)
 \quad\inn C^1_{\mathrm{loc}}(\R^{N-1}\times[0,H)).
\]
Next, we recall the following properties of $u_0$, which will be used in Section~\ref{sec:growth}; see also
\cite[Lemma~6]{CEGM16}.

\begin{lemma}\label{lem:contact}
Suppose that $\bar{\lambda}<H/2$. Then $u_0$ is nonnegative and
periodic with least period $2\bar{\lambda}$, and
\begin{equation}\label{eq:profile}
 \begin{gathered}
 u_0(2\bar{\lambda}-y)=u_0(y),\quad0\leq y\leq2\bar{\lambda},\\
 u_0'(0)=u_0'(\bar{\lambda})=0,\qquad
 u_0'>0\quad\inn(0,\bar{\lambda}),\qquad
 u_0''(0)>0>u_0''(\bar{\lambda}).
 \end{gathered}
\end{equation}
Moreover, \begin{enumerate}
    \item If $w_{\bar{\lambda}}\equiv0$, then $u(x,y)=u_0(y)$ in $\Sigma_H$.
If $w_{\bar{\lambda}}>0$ in $\Sigma_{\bar{\lambda}}$, then for each
$s\in(0,\bar{\lambda})$,
\[
 \inf_{x\in\R^{N-1}}w_{\bar{\lambda}}(x,s)=0.
\]
\item For any fixed $s\in(0,\bar{\lambda})$ and any sequence $(x_j)$ in
$\R^{N-1}$ such that $w_{\bar{\lambda}}(x_j,s)\to0$, we have
\begin{equation}\label{eq:limit}
 u(x_j+x,y)\longrightarrow u_0(y)
 \quad\inn C^1_{\mathrm{loc}}(\R^{N-1}\times[0,H)).
\end{equation}
\end{enumerate}
\end{lemma}

\begin{proof}
The properties \eqref{eq:profile} are easily from ODE theory and the arguments in \cite{FS16,CEGM16}. We follow the proof of \cite[Lemma~6]{CEGM16}.
Since $2\bar{\lambda}<H$, their argument applies
equally well to finite slabs by working in
$\Sigma_{H'}$ with $2\bar{\lambda}<H'<H$.

Thus, it remains to justify \eqref{eq:limit} for an arbitrary
sequence $\{x_j\}_{j\ge 1}$.
Applying the same normalization and compactness argument
as in \cite[(3.9)-(3.10)]{CEGM16}, with the contact
height fixed at $s$, we obtain that every subsequence
admits a further subsequence converging locally in
$C^1$ to a nonnegative solution symmetric about
$T_{\bar{\lambda}}$. Finally, by unique continuation and uniqueness of the Cauchy problem \eqref{eq:ode}, this limit necessarily coincides with $u_0$. 
\end{proof}

\begin{remark}\label{rmk: contradiction}
In particular, if $u>0$, then the case
$w_{\bar{\lambda}}\equiv0$ is impossible, since
otherwise $u(x,2\bar{\lambda})=0$.
Therefore, to prove Theorems~\ref{thm:monotonicity}
and~\ref{thm:classification}, it suffices to exclude
the case where $\bar{\lambda}<H/2$ and
$w_{\bar{\lambda}}>0$ in $\Sigma_{\bar{\lambda}}$. Finally, if $H<\infty$ and $u=0$ on $\{y=H\}$,
letting $\lambda\uparrow H/2$ in \eqref{eq:monotonicity}
and applying the same argument to $u(x,H-y)$,
we obtain $u(x,y)=u(x,H-y)$.
\end{remark}

\subsection{Linearization around \texorpdfstring{$u_0$}{u0}}\label{subsec:linearization}
To end up this section, we present the linearization for the equation $-\Delta u=f(u)$ and a technical argument for non-differentiable $f$.

Assume $\bar{\lambda}<H/2$. we set $f'=0$ at points where $f$ is
not differentiable and put
\[
 q(y)=f'(u_0(y)),\qquad L_0=-\frac{d^2}{dy^2}-q(y),
 \qquad 0<y<\bar{\lambda}.
\]
By \eqref{eq:profile}, $u_0$ is a $C^1$ diffeomorphism onto its
image on each compact subinterval of $(0,\bar{\lambda})$; and thus $q$ is well defined up to a null set. On the other hand, by differentiating
\eqref{eq:ode}, it is easy to show
\begin{equation}\label{eq:ground}
 -(u_0')''=q\,u_0',\qquad
 \lambda_1\big(L_0,(0,\bar{\lambda})\big)=0,
\end{equation}
where $\lambda_1$ denotes the first eigenvalue.

\begin{lemma}\label{lem:secant}
Let $U_j,V_j\geq0$ converge to $u_0$ in
$C^1_{\mathrm{loc}}(\Sigma_{\bar{\lambda}})$. Then
\[
 c_j=\int_0^1 f'\big((1-\theta)U_j+\theta V_j\big)\,d\theta
 \longrightarrow q
 \quad\inn L^p_{\mathrm{loc}}(\Sigma_{\bar{\lambda}}),\qquad 1\leq p<\infty,
\]
and $f(V_j)-f(U_j)=c_j(V_j-U_j)$.
\end{lemma}

\begin{proof}
Firstly, the identity follows from absolute continuity of $f$. Fix a compact
cylinder $\overline B\times I\subset\Sigma_{\bar{\lambda}}$ and write
$F_{j,\theta}=(1-\theta)U_j+\theta V_j$. Since $u_0'>0$ on $I$,
there is $c>0$ such that $\partial_yF_{j,\theta}\geq c$ for all
large $j$ and all $\theta\in[0,1]$. Let $J$ be a compact interval
containing the ranges of these functions and $u_0(I)$. For $g\in C(J)$,
a change of variables in $y$ yields
\[
 \int_{B\times I}|(f'-g)(F_{j,\theta})|\,dx\,dy
 \leq \frac{|B|}{c}\|f'-g\|_{L^1(J)}.
\]
The same estimate holds for $u_0$, after decreasing $c$ if necessary.
Since $g(F_{j,\theta})\to g(u_0)$ uniformly in $(x,y,\theta)$,
approximation of $f'$ in $L^1(J)$ gives $c_j\to q$ in $L^1(B\times I)$.
Finally, the bound $|c_j|,|q|\leq K$ gives the remaining exponents.
\end{proof}

\section{Growth of the reflection defect and the profile deviation}\label{sec:growth}
As the arguments in Section~\ref{sec:preliminaries}, throughout this section, we assume that
\begin{equation}\label{eq:stop}
 \bar{\lambda}<H/2,\qquad w_{\bar{\lambda}}>0\quad\inn\Sigma_{\bar{\lambda}}.
\end{equation}

Now, we introduce two key quantities for the proof of Theorem~\ref{thm:symmetry} and \ref{thm:classification}. Setting $y_*=\bar{\lambda}/2$ and $\phi(x,y)=u(x,y)-u_0(y)$, we define:
\begin{equation}\label{eq:errors}
 \begin{aligned}
 D(x)&=w_{\bar{\lambda}}(x,y_*)=u(x,3\bar{\lambda}/2)-u(x,\bar{\lambda}/2),\\
 E(x)&=\max_{0\leq y\leq3\bar{\lambda}/2}|\phi(x,y)|.
 \end{aligned}
\end{equation}
Intuitionally, $D$ tests the error for the standard moving plane argument, while $E$ is called the \textit{profile defect}, which measures the differency between the actual solution and the profile $u_0$.

Moreover, these quantities are compariable in different sizes. Indeed, by Lemma~\ref{lem:contact} and \eqref{eq:profile}, we have
\begin{equation}\label{eq:defect-bound}
 0<D\leq2E,\qquad \inf_{\R^{N-1}}D=0,
\end{equation}
and
\begin{equation}\label{eq:defect-limit}
D(x_j)\to0\ \Longrightarrow\ E(x_j)\to0.
\end{equation}
However, we shall show, in the next two subsections, they have the different growth behavior, which finally leads to the contradiction.

\subsection{An upper bound for the growth of \texorpdfstring{$D$}{D}}\label{subsec:D}
Firstly, we shall show that $D$, from the reflection difference of the solution $u$, grows bounded exponenetially.

\begin{lemma}\label{lem:positive}
Let $w$ be a \textit{positive} weak solution of
\[
 -\Delta w=q(y)w\quad\inn\Sigma_{\bar{\lambda}}.
\]
Then there is a constant $C=C(N,\bar{\lambda},q)>0$ such that
\begin{equation}\label{eq:polynomial}
 w(x,y_*)\leq C(1+|x-z|)^{\max\{N-3,0\}}w(z,y_*),
 \qquad x,z\in\R^{N-1}.
\end{equation}
In particular, for every $\sigma>0$ there is $C_\sigma>0$, independent
of $w$, such that
\[
 w(x,y_*)\leq C_\sigma e^{\sigma|x-z|}w(z,y_*).
\]
\end{lemma}

\begin{proof}
The proof is standard. By \cite[Lemma~2.2(6)]{Pinchover13}, the minimal heat
kernel of $-\Delta-q(y)$ satisfies
\[
 K_t((x,y_*),(z,y_*))
 =(4\pi t)^{-\frac{N-1}{2}}
 e^{-\frac{|x-z|^2}{4t}}k_t(y_*,y_*),
\]
where $k_t$ denotes the Dirichlet heat kernel of $L_0$.
By \eqref{eq:ground} and the spectral expansion,
$k_t(y_*,y_*)$ converges to a positive constant
as $t\to\infty$.

If $N\leq3$, then $-\Delta-q(y)$ is critical and hence
every positive solution is a multiple of $u_0'$.
If $N\geq4$, then $-\Delta-q(y)$ is subcritical and
its minimal Green function satisfies
\[
 G((x,y_*),(z,y_*))\geq c|x-z|^{3-N},
 \qquad |x-z|\geq1,
\]
by integrating the heat kernel over
$[|x-z|^2,2|x-z|^2]$.
By the minimal growth property of $G$ at infinity
\cite[Definition~2.4 and the discussion following it]
{Pinchover13}, together with Harnack's inequality
on a fixed small sphere centered at $(x,y_*)$, we obtain
\[
 w(z,y_*)\geq c\,w(x,y_*)G((x,y_*),(z,y_*))
\]
for $|x-z|\geq1$, where $c$ is independent of $x$
by horizontal translation invariance.
Thus \eqref{eq:polynomial} follows by applying
Harnack's inequality for $|x-z|\leq1$.
\end{proof}

Now, we show the growth of $D$ by the lemma above.
\begin{proposition}\label{prop:D}
For every $\varepsilon>0$, there exist $\ell>0$ and $\tau>0$ such that
\begin{equation}\label{eq:D}
 \max_{z\in\overline B_\ell(x)}D(z)\leq e^{\varepsilon\ell}D(x),\quad \forall x\in\R^{N-1},
\end{equation}
provided that $D(x)<\tau$.
\end{proposition}

\begin{proof}
We prove by contradiction. To begin with, fix $\varepsilon>0$. In Lemma~\ref{lem:positive} take
$\sigma=\varepsilon/2$ and choose $\ell>0$ so large that
$C_{\varepsilon/2}e^{\varepsilon\ell/2}<e^{\varepsilon\ell}$.
If \eqref{eq:D} fails for this $\ell$ and every $\tau>0$, then there
exist $x_j\in\R^{N-1}$ such that $D(x_j)\to0$, while
\[
\max_{|x|\leq\ell}D(x_j+x)>e^{\varepsilon\ell}D(x_j).
\]
Then, in $\Sigma_{\bar{\lambda}}$, we put
\[
 w_j=\frac{u(x_j+x,2\bar{\lambda}-y)-u(x_j+x,y)}{D(x_j)}.
\]
By \eqref{eq:stop} and \eqref{eq:errors}, $w_j>0$ and
$w_j(0,y_*)=1$. Moreover, \eqref{eq:limit} and \eqref{eq:profile}
give $u(x_j+x,y),\ u(x_j+x,2\bar{\lambda}-y)\to u_0$ in $C^1_{\mathrm{loc}}(\Sigma_{\bar{\lambda}})$.
Hence, by Lemma~\ref{lem:secant},
\[
 -\Delta w_j=c_jw_j,\qquad |c_j|\leq K,\qquad
 c_j\to q\quad\inn L^p_{\mathrm{loc}}(\Sigma_{\bar{\lambda}})
 \quad(1\leq p<\infty).
\]
On the other hand, by Harnack's inequality
\cite[Theorem~8.20]{GT} and interior elliptic estimates
\cite[Theorem~9.11]{GT},, up to
a subsequence, we obtain, $w_j\to w$ in $C^1_{\mathrm{loc}}(\Sigma_{\bar{\lambda}})$,
where $w>0$, $w(0,y_*)=1$ and $-\Delta w=q(y)w$.
Finally, since $\ell$ was fixed before taking the limit, we obtain
\[
 e^{\varepsilon\ell}
 \leq\max_{|x|\leq\ell}w(x,y_*)
 \leq C_{\varepsilon/2}e^{\varepsilon\ell/2}
 <e^{\varepsilon\ell}
\]
by Lemma~\ref{lem:positive}, leading to the contradiction.
\end{proof}

\subsection{A lower bound for the growth of \texorpdfstring{$E$}{E}}\label{subsec:E}
Next, we shall show that $E$ shares the opposite growth behavior:
\begin{proposition}\label{prop:E}
There exist $r>0$ and $\eta>0$ such that
\begin{equation}\label{eq:E}
 \max_{z\in\overline B_r(x)}E(z)>2E(x),\quad \forall x\in\R^{N-1},
\end{equation}
if $E(x)<\eta$.
\end{proposition}

The proof of Proposition~\ref{prop:E} uses the following Liouville theorem.
\begin{lemma}\label{lem:liouville}
Let $z\in C^1(\overline{\Sigma_{\bar{\lambda}}})$ with $z$ and
$\nabla z$ bounded. Suppose that $z$ satisfies the equation below in the weak sense and has the indicated traces.
\begin{equation}\label{eq:liouville}
 \begin{cases}
 -\Delta z=q(y)z &\inn\Sigma_{\bar{\lambda}},\\
 z(x,0)=0 & x\in\R^{N-1},\\
 \partial_y z(x,0)\geq0,\quad \partial_y z(x,\bar{\lambda})\geq0
 &x\in\R^{N-1}.
 \end{cases}
\end{equation}
Then $z\equiv0$ in $\Sigma_{\bar{\lambda}}$.
\end{lemma}

\begin{proof}
To simplify, set $p=u_0'/u_0''(0)$. By \eqref{eq:profile}
and \eqref{eq:ground}, we have
\[
 p''+qp=0,\qquad p(0)=0,\qquad p'(0)=1,\qquad
 p'(\bar{\lambda})<0.
\]

We take a nonnegative Schwartz function $\rho$ on
$\R^{N-1}$, positive near the origin, such that
\[
 \int_{\R^{N-1}}\rho=1,\qquad
 \operatorname{supp}\widehat{\rho}\subset\overline B_1.
\]
For $R>0$, we put
\[
 \rho_R(x)=R^{1-N}\rho(x/R),\qquad z_R=\rho_R*_x z,
\]
where the convolution is taken with respect to $x$.
Then, by \eqref{eq:liouville} and the nonnegativity of
$\rho$, we have
\[
 \begin{cases}
 -\Delta z_R=q(y)z_R&\inn\Sigma_{\bar{\lambda}},\\
 z_R(x,0)=0,\\
 \partial_y z_R(x,0)\geq0,\quad
 \partial_y z_R(x,\bar{\lambda})\geq0.
 \end{cases}
\]
On the other hand, since the horizontal Fourier transform of
$z_R(\cdot,y)$ is supported in $\overline B_{1/R}$, by
Bernstein's inequality \cite[Lemma~2.1]{BCD11}, we obtain
\begin{equation}\label{eq:bernstein}
 \|\Delta_x z_R(\cdot,y)\|_\infty
 \leq CR^{-2}\|z_R(\cdot,y)\|_\infty.
\end{equation}

Now, for each fixed $x$, we have
\[
 (\partial_{yy}+q)
 \big(z_R(x,y)-\partial_y z_R(x,0)p(y)\big)
 =-\Delta_x z_R(x,y),
\]
with zero Cauchy data at $y=0$. Hence, by Gronwall's
inequality and \eqref{eq:bernstein}, we obtain
\begin{equation}\label{eq:ode-estimate}
 \begin{aligned}
 &\|z_R-\partial_y z_R(\cdot,0)p\|_\infty\\
 &\quad+\|\partial_y z_R(\cdot,\bar{\lambda})
 -p'(\bar{\lambda})\partial_y z_R(\cdot,0)\|_\infty\\
 &\leq C\|\Delta_x z_R\|_\infty
 \leq CR^{-2}\|z_R\|_\infty,
 \end{aligned}
\end{equation}
where $C>0$ is independent of $R$.

Here, the key observation is that $p'(\bar{\lambda})<0$
while both $\partial_y z_R(\cdot,0)$ and
$\partial_y z_R(\cdot,\bar{\lambda})$ are nonnegative.
Thus,
\[
 \begin{aligned}
 |p'(\bar{\lambda})|\|\partial_y z_R(\cdot,0)\|_\infty
 &\leq\|\partial_y z_R(\cdot,\bar{\lambda})
 -p'(\bar{\lambda})\partial_y z_R(\cdot,0)\|_\infty\\
 &\leq CR^{-2}\|z_R\|_\infty.
 \end{aligned}
\]
Substituting this into \eqref{eq:ode-estimate} yields
\[
 \|z_R\|_\infty\leq CR^{-2}\|z_R\|_\infty.
\]
Taking $R$ sufficiently large, we obtain $z_R\equiv0$
and, in particular,
\[
 0=\partial_y z_R(\cdot,0)
 =\rho_R*_x\partial_y z(\cdot,0).
\]
Since $\rho_R$ is positive near the origin and
$\partial_y z(\cdot,0)$ is continuous and nonnegative,
we deduce that $\partial_y z(\cdot,0)\equiv0$.

Finally, since $z(x,0)=\partial_y z(x,0)=0$, extending
both $z$ and $q$ by zero to $y<0$, we still have
$-\Delta z=q(y)z$ in the weak sense across $\{y=0\}$.
Hence, by the unique continuation principle
\cite{Aronszajn57}, we obtain $z\equiv0$ in
$\Sigma_{\bar{\lambda}}$, as desired.
\end{proof}

Finally, we prove Proposition~\ref{prop:E}, whose arguments are analogue to Proposition~\ref{prop:D}.
\begin{proof}[Proof of Proposition~\ref{prop:E}]
If the assertion fails, then,
taking $r=j$ and $\eta=1/j$, there exist $x_j\in\R^{N-1}$
such that $E(x_j)\to0$, while
\[
 \max_{|x|\leq j}E(x_j+x)\leq2E(x_j).
\]
Then, by \eqref{eq:defect-bound}, we may put
\[
 z_j(x,y)=\frac{u(x_j+x,y)-u_0(y)}{E(x_j)}.
\]
By \eqref{eq:errors}, we have
\begin{equation}\label{eq:normalization}
 |z_j|\leq2\quad\inn B_j\times[0,3\bar{\lambda}/2],
 \qquad
 \max_{0\leq y\leq3\bar{\lambda}/2}|z_j(0,y)|=1.
\end{equation}
Moreover, as in the proof of Proposition~\ref{prop:D},
\[
 -\Delta z_j=c_jz_j,\qquad |c_j|\leq K,\qquad
 z_j(x,0)=0.
\]

Here, we observe that, by \eqref{eq:profile},
\[
 z_j(x,y)=z_j(x,2\bar{\lambda}-y)
 +\frac{w_{\bar{\lambda}}(x_j+x,2\bar{\lambda}-y)}
 {E(x_j)}
\]
for $3\bar{\lambda}/2\leq y\leq7\bar{\lambda}/4$.
Since
\[
 \frac{w_{\bar{\lambda}}(x_j,y_*)}{E(x_j)}
 =\frac{D(x_j)}{E(x_j)}\leq2,
\]
by Harnack's inequality, we deduce that $z_j$ is
locally uniformly bounded up to $y=7\bar{\lambda}/4$.
Hence, by standard elliptic estimates, up to a subsequence,
we obtain
\[
 z_j\to z\quad\inn
 C^1_{\mathrm{loc}}(\R^{N-1}\times[0,7\bar{\lambda}/4)).
\]
In particular, by \eqref{eq:normalization},
\begin{equation}\label{eq:normalization-limit}
 |z|\leq2\quad\inn\Sigma_{3\bar{\lambda}/2},
 \qquad
 \max_{0\leq y\leq3\bar{\lambda}/2}|z(0,y)|=1.
\end{equation}

On the other hand, since
\[
 u(x_j+x,y)=u_0(y)+E(x_j)z_j(x,y)
 \to u_0(y)\quad\inn C^1_{\mathrm{loc}}
 (\Sigma_{\bar{\lambda}}),
\]
by Lemma~\ref{lem:secant}, we have
\[
 -\Delta z=q(y)z\quad\inn\Sigma_{\bar{\lambda}}.
\]
Moreover, by Lemma~\ref{lem:plane}, the nonnegativity
of $u$ and \eqref{eq:profile}, we obtain
\[
 z(x,0)=0,\qquad
 \partial_y z(x,0)\geq0,\qquad
 \partial_y z(x,\bar{\lambda})\geq0.
\]
Since $\nabla z$ is bounded in $\Sigma_{\bar{\lambda}}$
by standard elliptic estimates and
\eqref{eq:normalization-limit}, Lemma~\ref{lem:liouville}
yields $z\equiv0$ in $\Sigma_{\bar{\lambda}}$.

Finally, taking a weak star limit of $c_j$ in
$L^\infty(\Sigma_{7\bar{\lambda}/4})$, we have
\[
 -\Delta z=cz\quad\inn\Sigma_{7\bar{\lambda}/4},
 \qquad |c|\leq K.
\]
Hence, by the unique continuation principle, we obtain $z\equiv0$ in
$\Sigma_{7\bar{\lambda}/4}$, contradicting
\eqref{eq:normalization-limit}.
\end{proof}

\section{The height-dependent sliding method}\label{sec:sliding}
In this section, we present the key estimates for the new sliding method. Let $u$ and $v$ be as in Theorem~\ref{thm:comparison}. We may assume
$v\not\equiv0$. We write $B_r(x)$ for a ball in $\R^{N-1}$ and
$B_r=B_r(0)$. We use the local maximum principle, the weak Harnack
inequality and interior estimates (cf. \cite{GT}). Set
\begin{equation}\label{eq:gap}
 h_0(x,y)=v(x)-u(x,y),\qquad A(x)=v(x)+|f(0)|.
\end{equation}
By \eqref{eq:comparison-hypotheses} and the ordering $u\leq v$,
\begin{equation}\label{eq:gap-inequality}
 (-\Delta+K)h_0\geq0\quad\inn\R^N_+,\qquad h_0(x,0)=v(x).
\end{equation}
The strong minimum principle gives $0<h_0(x,y)\leq v(x)$ for $y>0$. On the other hand, since $|\Delta_x A|\leq(K+1)A$, Harnack's inequality and the interior
gradient estimate give
\begin{equation}\label{eq:weight}
 \sup_{B_1(x)}(A+|\nabla A|)\leq C A(x).
\end{equation}

\begin{lemma}\label{lem:separation}
For every $d>0$ there exists $c_d>0$ such that
\begin{equation}\label{eq:separation}
 h_0(x,y)\geq c_d A(x)\qquad\inn\overline{\Sigma_d}.
\end{equation}
\end{lemma}

\begin{proof}
We prove by contradiction. Suppose that, for some $d>0$,
there exist $x_j\in\R^{N-1}$ and $y_j\to y_0$ in $[0,d]$
such that
\[
 \frac{h_0(x_j,y_j)}{A(x_j)}\to0.
\]
To simplify, setting $A_j=A(x_j)$, we put
\[
 v_j(x)=\frac{v(x_j+x)}{A_j},\qquad
 h_{0,j}(x,y)=\frac{h_0(x_j+x,y)}{A_j},\qquad
 f_j(s)=\frac{f(A_js)}{A_j}.
\]
Then, by \eqref{eq:weight}, $v_j$ is locally uniformly
bounded. On the other hand, $f_j$ is Lipschitz continuous
with the same constant $K$, and $v_j(0)+|f_j(0)|=1$.
Hence, by the Arzel\`a-Ascoli theorem and standard
elliptic estimates, up to a subsequence, we obtain
$f_j\to f_*$ locally uniformly and $v_j\to v_*$ in
$C^1_{\mathrm{loc}}(\R^{N-1})$, where
\[
 -\Delta_x v_*=f_*(v_*),\qquad v_*(0)+|f_*(0)|=1.
\]
In particular, $v_*\not\equiv0$ in $B_1$.

Now, take a nonzero $\psi\in C_c^\infty(B_1)$ such that
$0\leq\psi\leq v_j$ for all sufficiently large $j$.
Let $z$ be the solution of
\[
 \begin{cases}
 (-\Delta+K)z=0&\inn B_1\times(0,d+2),\\
 z=\psi&\on B_1\times\{0\},\\
 z=0&\on B_1\times\{d+2\}\cup\partial B_1\times(0,d+2).
 \end{cases}
\]
Then, by \eqref{eq:gap-inequality} and the maximum
principle, we have
\[
 0<z\leq h_{0,j}\leq v_j
 \quad\inn B_1\times(0,d+2).
\]
If $y_0>0$, letting $j\to\infty$, we obtain
\[
 0<z(0,y_0)\leq\lim_{j\to\infty}h_{0,j}(0,y_j)=0,
\]
a contradiction.

Finally, if $y_0=0$, we observe that
$v_*(0)\geq z(0,1)>0$. Hence, we may further choose
$\psi(0)>0$. Arguing as above, we obtain
\[
 0<\psi(0)=z(0,0)
 \leq\lim_{j\to\infty}h_{0,j}(0,y_j)=0,
\]
again a contradiction.
\end{proof}

\begin{remark}
The lemma above gives a \textit{uniform} separation between $u$ and $v$, relative to $A(x)$ in any strip of finite height.
Indeed, the strict inequality $u<v$ alone does not exclude the possibility that $u$ approaches $v$ as
$|x|\to\infty$. Moreover, by \eqref{eq:weight} and
\eqref{eq:separation}, for each fixed $d>0$, there
exists $\delta>0$ such that
\[
 u(x,y)<v(x+\rho e)
 \quad\inn\overline{\Sigma_d},\qquad
 0\leq\rho\leq\delta,\quad e\in S^{N-2}.
\]
This enables us to start the sliding method below.
\end{remark}

\subsection{Derivative estimates near a contact point}\label{subsec:derivatives}

Fix $e\in S^{N-2}$ and write $v_e=\partial_e v$ and
$v_{ee}=\partial_{ee}v$. For $\rho\geq0$, we denote the difference between the horizontal translation:
\begin{equation}\label{eq:difference}
 D_\rho(x)=v(x)-v(x+\rho e).
\end{equation}
For the differences in \eqref{eq:difference} we use the comparisons for all intermediate
translations up to the displacement $s$.

\begin{lemma}\label{lem:derivative}
There exist $s_0\in(0,1/32]$ and $C_0>0$, depending only on $N$ and
$K$, with the following property. Let $y_0>16$, $m=h_0(0,y_0)$ and
$0<s\leq s_0$. Suppose that
\begin{equation}\label{eq:near-contact}
 \begin{aligned}
 D_\rho(x)&\leq h_0(x,y),
 && x\in B_2,\ y_0-1<y\leq y_0,\ 0\leq\rho\leq s,\\
 D_s(0)&\geq m/2.
 \end{aligned}
\end{equation}
Then
\begin{equation}\label{eq:derivatives}
 -v_e(se)\geq\frac{m}{4s},\qquad |v_{ee}(se)|\leq C_0\frac{m}{s}.
\end{equation}
\end{lemma}

\begin{proof}
To begin with, we claim that
\begin{equation}\label{eq:difference-bound}
 \sup_{B_{1/4}}|D_\rho|\leq Cm,\qquad 0\leq\rho\leq s.
\end{equation}
Indeed, since $-\Delta_xD_\rho=c_\rho D_\rho$ with
$|c_\rho|\leq K$, by the local maximum principle,
\eqref{eq:near-contact} and the weak Harnack inequality
applied to \eqref{eq:gap-inequality}, we obtain
\[
 \sup_{B_1}D_\rho^+
 \leq C\int_{B_2}D_\rho^+\,dx
 \leq C\int_{y_0-1}^{y_0}\int_{B_2}h_0(x,y)\,dx\,dy
 \leq Ch_0(0,y_0)=Cm.
\]
Thus, $D_\rho\leq C_1m$ in $B_1$ for every $0\leq\rho\leq s$.
On the other hand, setting $G=(C_1+1)m-D_s$, we have
$G\geq m$ and $|\Delta_xG|\leq CG$ in $B_1$.
Hence, by Harnack's inequality and \eqref{eq:near-contact},
$\sup_{B_{1/2}}G\leq CG(0)\leq Cm$, which implies
$D_s\geq-Cm$ in $B_{1/2}$. Observing that
$D_\rho(x)=D_s(x)-D_{s-\rho}(x+\rho e)$, we readily
obtain \eqref{eq:difference-bound}.

Next, set $M(r)=\sup_{B_r}|v_e|$. Since $f$ is Lipschitz
continuous, $-\Delta_xv_e=cv_e$ in the weak sense for
some $|c|\leq K$. For $1/8\leq r<R\leq1/4$, taking
$\rho=\theta s(R-r)$ with $0<\theta<1/2$, by
\eqref{eq:difference-bound} and interior gradient estimates,
we obtain
\[
 M(r)\leq\frac{\sup_{B_r}|D_\rho|}{\rho}
 +\rho\sup_{B_{(r+R)/2}}|\nabla v_e|
 \leq\frac{Cm}{\theta s(R-r)}+C\theta sM(R).
\]
Choosing $\theta$ sufficiently small such that
$C\theta s\leq1/4$ and iterating the above inequality
along $r_j=1/4-2^{-j}/8$, we deduce that $M(1/8)\leq Cm/s$.
Applying the interior gradient estimate again yields
\begin{equation}\label{eq:gradient-bound}
 \sup_{B_{1/16}}|\nabla v_e|\leq C_0\frac{m}{s}.
\end{equation}

Finally, since $s\leq1/32$, by \eqref{eq:gradient-bound} and \eqref{eq:near-contact}, we obtain
\[
 -v_e(se)\geq\frac{D_s(0)}s-C_0m
 \geq\frac{m}{2s}-C_0m\geq\frac{m}{4s},
\]
provided that $s_0$ is sufficiently small.
This proves \eqref{eq:derivatives}.
\end{proof}

\subsection{Sliding with a height-dependent displacement}\label{subsec:sliding}
Finally, we introduce the height-dependent sliding method. For $d>16$, $\lambda\geq0$ and $0\leq y\leq d$, we set
\begin{equation}\label{eq:slide}
 s_\lambda(y)=\lambda\left(1-\frac yd\right)^2,\qquad
 h_\lambda(x,y)=v(x+s_\lambda(y)e)-u(x,y).
\end{equation}
At $\lambda=0$ this agrees with \eqref{eq:gap}. At $y=d$ the
displacement vanishes for every $\lambda$.

\begin{lemma}\label{lem:sliding}
There exists $\delta>0$, independent of $d>16$ and $e\in S^{N-2}$,
such that
\begin{equation}\label{eq:small-slides}
 h_\lambda\geq0\quad\inn\overline{\Sigma_d}
 \qquad(0\leq\lambda\leq\delta).
\end{equation}
\end{lemma}

\begin{proof}
To begin with, by \eqref{eq:weight} and
Lemma~\ref{lem:separation}, we may choose $0<\delta\leq s_0$
sufficiently small such that $2C_0\delta\leq1/8$ and
\[
 v(x+\rho e)-u(x,y)\geq\frac12c_{16}A(x)
 \quad\inn\overline{\Sigma_{16}},\qquad
 0\leq\rho\leq\delta.
\]
Now, fix $d>16$ and set
\begin{equation}\label{eq:sliding-infimum}
 I(\lambda)=\inf_{(x,y)\in\overline{\Sigma_d}}
 \frac{h_\lambda(x,y)}{A(x)}.
\end{equation}
By \eqref{eq:weight} and \eqref{eq:separation}, $I$ is
Lipschitz continuous on $[0,\delta]$ and $I(0)\geq c_d>0$.
Suppose by contradiction that \eqref{eq:small-slides}
fails. Then there exists $\lambda_*\in(0,\delta)$ such that
$I(\lambda_*)=0$, while $I(\lambda)>0$ for every
$0\leq\lambda<\lambda_*$. To simplify, write
$h=h_{\lambda_*}$ and $s=s_{\lambda_*}$.

Firstly, for any $(x,y)$ with $16<y<d$ and
$h(x,y)\leq h_0(x,y)/2$, we have
$D_{s(y)}(x)=h_0(x,y)-h(x,y)\geq h_0(x,y)/2$.
On the other hand, since $s(\tau)\geq s(y)$ for
$y-1<\tau\leq y$, for each $0\leq\rho\leq s(y)$,
there exists $0\leq\lambda\leq\lambda_*$ such that
$\rho=s_\lambda(\tau)$. Hence, by the choice of
$\lambda_*$, we obtain
\[
 D_\rho(z)=h_0(z,\tau)-h_\lambda(z,\tau)
 \leq h_0(z,\tau),\qquad z\in\R^{N-1}.
\]
Thus, \eqref{eq:near-contact} holds up to a horizontal
translation.

Here, we note that, by the definition of s: \eqref{eq:slide},
\begin{equation}\label{eq:quadratic}
 (s')^2=2ss'',\qquad s''=\frac{2\lambda_*}{d^2}.
\end{equation}
Hence, by Lemma~\ref{lem:derivative}, \eqref{eq:quadratic}
and the choice of $\delta$, we deduce that
\begin{equation}\label{eq:strict-sliding}
 \begin{aligned}
 (-\Delta+K)h
 &\geq-s''v_e-(s')^2v_{ee}\\
 &\geq\frac{h_0s''}{s}\left(\frac14-2C_0s\right)
 \geq\frac{h_0s''}{8s}=\frac{h_0}{4(d-y)^2},
 \end{aligned}
\end{equation}
where the derivatives of $v$ are evaluated at $x+s(y)e$.

Finally, setting $b=h/A$, for each $\varepsilon>0$,
we take a minimum point of
$b(x,y)+\varepsilon\sqrt{1+|x|^2}$ in
$\overline{\Sigma_d}$. Since $I(\lambda_*)=0$, at such
a point we have $b\to0$ as $\varepsilon\to0$.
In particular, by the choice of $\delta$,
$h(x,d)=h_0(x,d)$ and \eqref{eq:separation}, we have
$16<y<d$ and $h\leq h_0/2$ for $\varepsilon$ sufficiently
small. Moreover, $|\nabla b|\leq\varepsilon$ and
$\Delta b\geq-(N-1)\varepsilon$.
Hence, by \eqref{eq:weight} and \eqref{eq:strict-sliding},
we obtain
\[
 0<\frac{c_d}{4d^2}
 \leq-\Delta b-2\frac{\nabla A}{A}\cdot\nabla b
 +\left(K-\frac{\Delta_x A}{A}\right)b
 \leq C(\varepsilon+b)\to0,
\]
leading to a contradiction, since $d$ is fixed.
\end{proof}

\section{Proof of the main results}\label{sec:proofs}
\subsection{Proof of Theorems~\ref{thm:monotonicity} and~\ref{thm:classification}}\label{subsec:proof-monotonicity}
We first prove both Theorem~\ref{thm:monotonicity} and \ref{thm:classification}. In order to bridge the different sizes in \eqref{eq:defect-bound} and \eqref{eq:defect-limit}, we present the following lemma:
\begin{lemma}\label{lem:exit}
Let $D,E:\R^{N-1}\to(0,\infty)$ be continuous functions satisfying
\eqref{eq:D} for every $\varepsilon>0$ with some $\ell,\tau>0$
and \eqref{eq:E} for some $r,\eta>0$. In addition, suppose that $D\leq2E$ and that
\eqref{eq:defect-limit} holds.
Then $\inf_{\R^{N-1}}D>0$.
\end{lemma}

\begin{proof}
Suppose that there exist
$x_j\in\R^{N-1}$ such that $D(x_j)\to0$, and hence
$E(x_j)\to0$.

To show contradiction, we fix $0<\varepsilon<(\log2)/r$ and
choose $\ell,\tau>0$ as in \eqref{eq:D}.
Then, starting from $x_j$ and iterating \eqref{eq:E}
until $E$ first reaches or exceeds $\eta$, we obtain
$z_j\in\R^{N-1}$ such that
\[
 E(z_j)\geq\eta,\qquad |z_j-x_j|\leq rn_j,
\]
where we choose
\[n_j:=\left\lceil
 \frac{\log(\eta/E(x_j))}{\log2}
 \right\rceil.\]
On the other hand, we divide the segment joining
$x_j$ and $z_j$ into $k_j\leq1+rn_j/\ell$ steps
of length at most $\ell$. Since $D\leq2E$, we have
\[
 \begin{aligned}
 e^{\varepsilon\ell k_j}D(x_j)
 &\leq2e^{\varepsilon(\ell+rn_j)}E(x_j)\\
 &\leq2e^{\varepsilon(\ell+r)}
 \eta^{\frac{\varepsilon r}{\log2}}
 E(x_j)^{1-\frac{\varepsilon r}{\log2}}
 \longrightarrow0,
 \end{aligned}
\]
where we have used the choice of $\varepsilon$.
In particular, for $j$ sufficiently large, the above
quantity is less than $\tau$. Hence, by induction,
we may apply \eqref{eq:D} at each step and obtain
\[
 D(z_j)\leq e^{\varepsilon\ell k_j}D(x_j)\to0.
\]
Consequently, $E(z_j)\to0$, contradicting to $E(z_j)\geq\eta$.
\end{proof}

\begin{proof}[Proof of Theorems~\ref{thm:monotonicity}
and~\ref{thm:classification}]
As mentioned in Section~\ref{sec:preliminaries},
it suffices to exclude \eqref{eq:stop}.
Suppose by contradiction that \eqref{eq:stop} holds.
Then, by Propositions~\ref{prop:D} and~\ref{prop:E},
together with \eqref{eq:defect-bound} and
\eqref{eq:defect-limit}, Lemma~\ref{lem:exit} yields
\[
 \inf_{\R^{N-1}}D>0,
\]
contradicting \eqref{eq:defect-bound}. We complete the proof.
\end{proof}

\subsection{Proof of Theorem~\ref{thm:comparison}}\label{subsec:proof-symmetry}

\begin{proof}[Proof of Theorem~\ref{thm:comparison}]
We give the final arguments by the method of continuity. Without loss of generality, we may assume that
$v\not\equiv0$. To begin with, let $\mathcal A$ denote
the set of all $z\in\R^{N-1}$ such that
\begin{equation}\label{eq:all-translates}
 u(x,y)\leq v(x+z)\quad\mbox{for all }(x,y)\in\R^N_+.
\end{equation}
Clearly, $0\in\mathcal A$ and $\mathcal A$ is closed
by continuity of $v$.

On the other hand, for each $z\in\mathcal A$, applying
Lemma~\ref{lem:sliding} to $u$ and $v(\cdot+z)$ and
letting $d\to\infty$, by \eqref{eq:slide}, we obtain
\[
 u(x,y)\leq v(x+z+\lambda e)
 \quad\inn\R^N_+,\qquad
 0\leq\lambda\leq\delta,\quad e\in S^{N-2},
\]
where we have used the fact that $\delta$ is independent
of $d$ and $e$. Thus $B_\delta(z)\subset\mathcal A$,
and consequently $\mathcal A$ is open.

Hence, by the connectedness of $\R^{N-1}$, we have
$\mathcal A=\R^{N-1}$. Taking the infimum over $z$
in \eqref{eq:all-translates} yields
\eqref{eq:comparison}, as desired.
\end{proof}

\section*{Acknowledgements}
The work of Juncheng Wei was supported by the National R\&D Program of China
(Grant No.~2022YFA1005602) and by the Hong Kong General Research Fund
(Grant No.~14303125, ``On Fujita equation in the critical or supercritical regime'').

\section*{Declaration of AI assistance}
The first author became interested in the two open problems of Berestycki, Caffarelli and Nirenberg \cite{BCN97} two years ago. His initial attempt was to extend the rotating plane method to higher dimensions, where one of the difficulties was to preserve the \textit{sign} of the reflection difference on the boundary of certain polyhedral domains. Another idea was inspired by the works of Dancer \cite{Dancer92,Dancer09} and \cite{CEGM16}, he was led to the following question: can a positive solution admit a profile in its hull which \textit{vanishes} at some interior point, in view of the rigidity imposed by the elliptic equation and the Dirichlet boundary condition?

The author then attempted to use an improvement of flatness argument around such a limiting profile to show that the solution itself must vanish at some interior point. However, in subsequent discussions with ChatGPT (OpenAI), the idea of comparing the profile defect with the reflection error at the critical position of the moving plane arose. In particular, the different growth behaviors of these two quantities lead to a contradiction through an iteration argument. Moreover, introducing the height-dependent sliding method to deal with comparison at different variables was also developed through a series of interactions between the first author and ChatGPT.

ChatGPT was further used to assist with intermediate calculations, literature searches. The authors take full responsibility for the mathematical results and the contents of this paper.

\vspace{1em}

\begin{center}
    \textit{Where the moving plane ends, the story continues...}
\end{center}

\bibliographystyle{plain}
\bibliography{arxiv}

\end{document}